\documentclass[a4paper,oneside,10pt]{amsart}
\usepackage{fullpage}
\usepackage{bm}
\usepackage[pdftex]{graphicx,xcolor}
\usepackage[pdftex]{hyperref}
\usepackage{ascmac}
\usepackage{amsmath}
\usepackage{amscd}
\usepackage{amssymb}
\usepackage{amsfonts}
\usepackage{amsthm}
\usepackage[all]{xy}
\usepackage{mathtools}
\usepackage{enumerate}
\usepackage{tikz}
\usepackage{hyperref}
\usepackage{thm-restate}
\usepackage[shortlabels]{enumitem}
\usepackage{tikz-3dplot}
\usepackage{appendix}
\usepackage{url}
\usepackage{enumitem}

\newtheorem{thm}{Theorem}

\newtheorem{lem}[thm]{Lemma}

\newtheorem{obs}[thm]{Observation}

\newcommand{\twr}{\textrm{twr}}

\title{On the geometric Ramsey problem of Graham and Rothschild}
\author{Koki Furukawa}

\begin{document}

\maketitle
\date{}
\begin{center}
{\footnotesize
Department of Applied Mathematics, \\
Faculty of Mathematics and Physics, Charles University, Czech Republic \\
\texttt{koki@kam.mff.cuni.cz}\\
}
\end{center}

\begin{abstract}
We prove that any red–blue edge colouring of the complete graph on the vertices of the $(2\uparrow\uparrow16)$-dimensional hypercube contains a monochromatic planar $K_4$.
\end{abstract}

\vspace{-0.5em}

\section{Introduction}
For a positive integer $n$, let $Q_n := \{0,1\}^n$,
and for a finite set $V$, let $K(V)$ denote the complete
graph on $V$.
Graham and Rothschild proposed the following problem: what is the minimum dimension $n_0$ such that 
any red-blue edge colouring of $K(Q_{n_0})$ contains a monochromatic planar $K_4$?
In \cite{graham1971ramsey}, they gave the upper bound $n_0 \leq F(F(F(F(F(F(F(12)))))))$, where $F(m) = 2 \uparrow^m 3$
\footnote{
We define
$a \uparrow^1 b = a^b$, $a \uparrow^n 0 = 1$ for $a, b \geq 0$ and $n \geq 1$,  and $a \uparrow^n b = a \uparrow^{n-1} ( a \uparrow^n (b-1))$ for $b \geq 1$ and $n \geq 2$.
}.
Lavrov, Lee and Mackey~\cite{lavrov2014improved} significantly improved the upper bound to
$n_0 < 2 \uparrow \uparrow \uparrow 6$.
By refining their argument, Lipka~\cite{lipka2019further} showed $n_0 < 2 \uparrow \uparrow \uparrow 5$.
In this paper, we prove $n_0 < 2 \uparrow \uparrow 16$.

\begin{thm} \label{thm:main}
Any red–blue edge colouring of the complete graph on the vertices of $(2\uparrow\uparrow16)$-dimensional hypercube contains a monochromatic planar $K_4$.
\end{thm}

To prove this, we use the following result.

\begin{lem}[Lavrov, Lee and Mackey~\cite{lavrov2014improved}] \label{lemma:key}
Any red–blue edge colouring of $K(Q_6)$ such that all parallel edges
receive the same colour contains a monochromatic planar $K_4$.
\end{lem}

\noindent\textbf{Preliminaries.} 
For each $12$-element subset $S = \{ s_1 < \cdots < s_{12} \} \subset [n]$, we can define a six-dimensional affine copy of $Q_6$ in $Q_n$
$$
Q(S) := \{ \mathbf{1}_{\{s_{1+x_1}, s_{3+x_2}, s_{5+x_3}, s_{7+x_4}, s_{9+x_5}, s_{11+x_6}\}} : (x_1, \ldots, x_6) \in \{ 0, 1 \}^6 \}.
$$
Let us denote the edge in $K(Q(S))$ corresponding to the edge $e = \{ (x_1, \ldots, x_6), (x'_1, \ldots, x'_6) \}$ in $K(Q_6)$ as
$$
Q(S)[e] := \{ \mathbf{1}_{\{s_{1+x_1}, s_{3+x_2}, s_{5+x_3}, s_{7+x_4}, s_{9+x_5}, s_{11+x_6}\}}, \mathbf{1}_{\{ s_{1+x'_1}, s_{3+x'_2}, s_{5+x'_3}, s_{7+x'_4}, s_{9+x'_5}, s_{11+x'_6} \}} \},
$$
where $\mathbf{1}_A$ is an indicator vector for $A \subseteq [n]$.
Given a red-blue edge colouring $\chi : E(K(Q_n)) \rightarrow \{0, 1 \}$ of $K(Q_n)$,
each $12$-element subset $S \subset [n]$ induces an edge colouring
$\chi_S: E(K(Q_6)) \to \{0,1 \}$ defined by
$\chi_S(e):=\chi(Q(S)[e])$ 
for every $e\in E(K(Q_6))$.
For any two distinct 12-element subsets $S, S' \subset [n]$, the induced edge colourings of $K(Q(S))$ and $K(Q(S'))$ are said to \textit{be the same} if $\chi_S (e)=\chi_{S'} (e)$
for every edge $e$ of $K(Q_6)$.
Let $r_k (s,t)$ be the minimum number $N$ such that any edge colouring of $t$ colours of the $k$-uniform complete hypergraph on $N$ vertices contains a monochromatic clique of size $s$.

\begin{obs} \label{obs:ramsey}
$$
r_{12} (13, 2^{2016}) < 2\uparrow\uparrow16.
$$
\end{obs}
The proof is presented in the Appendix.

\begin{proof}[Proof of Theorem \ref{thm:main}]
Assume $n \geq r_{12} (13, 2^{\binom{2^6}{2}}) = r_{12} (13, 2^{2016})$ and choose an arbitrary red–blue edge colouring $\chi$ of $K(Q_n)$. 
Since there are $\binom{2^6}{2}$ ways to colour the edges of $K(Q_6)$ with red and blue, there exists a 13-element subset $T = \{ t_1 < \cdots < t_ {13} \} \subset [n]$ such that $\chi_S=\chi_{S'}$ for any two distinct 12-element subsets $S, S' \subset T$. 
Choose $S := T \backslash \{ t_{13} \}$ and fix two distinct parallel edges $e, e'$ of $K(Q_6)$.
Then, there exist $I \in \bigcup_{k=1}^5 \binom{[6]}{k}$, $(a_i)_{i \in I} \in \{ 0,1 \}^I$ and $\varepsilon = (\varepsilon_i)_{i \in [6] \backslash I}, \, \varepsilon' = (\varepsilon'_i)_{i \in [6] \backslash I} \in \{0, 1\}^{[6] \backslash I}$, such that we can express $e$ and $e'$ as 
$$
e = \{ (x_1, \ldots, x_6) \in \{0,1\}^6 : x_i = \varepsilon_i \,\, \mbox{for} \,\, i \in [6] \backslash I, (x_i)_{i \in I} \in \{(a_i)_{i \in I}, (1-a_i)_{i \in I}\}\}
$$
$$
e' = \{ (x_1, \ldots, x_6) \in \{0,1\}^6 : x_i = \varepsilon'_i \,\, \mbox{for} \,\, i \in [6] \backslash I, (x_i)_{i \in I} \in \{(a_i)_{i \in I}, (1-a_i)_{i \in I}\}\}.
$$
Assume $\{ j_1 < \cdots < j_m \} = \{ i \in [6] \backslash I: \varepsilon_i = 0 \}$.
We set $e^0 := e$ and for each $r \in [m]$, let $e^r$ be the edge obtained by changing the $j_r$-th coordinate at both endpoints of $e^{r-1}$ from $0$ to $1$.
Then, 
$$
Q(T \backslash \{t_{2j_r - 1} \})[e^{r-1}] = Q(T \backslash \{t_{2j_r + 1} \})[e^r]
$$
holds for every $r \in [m]$. 
Since the edge colourings of $K(Q(T \backslash \{t_{2j_r - 1} \}))$ and $K(Q(T \backslash \{t_{2j_r + 1} \}))$ are the same, we have 
$\chi_S (e^{r-1}) = \chi_S (e^r)$.
Therefore, by repeating this process from $r=1$ to $r=m$, we obtain $\chi_S (e) = \chi_S (e^0) = \chi_S (e^1) = \cdots = \chi_S (e^m)$.
By exactly the same argument, we also obtain $\chi_S (e') = \chi_S (e^m)$ for 
$\varepsilon' = (\varepsilon'_i)_{i \in [6] \backslash I}$.
Therefore, $\chi_S (e) = \chi_S (e')$. Thus, all parallel edges of $K(Q(S))$ receive the same colour, which completes the proof by Lemma~\ref{lemma:key} and Observation~\ref{obs:ramsey}.
\end{proof}

\section*{Appendix}
\begin{proof}[Proof of Observation~\ref{obs:ramsey}]
Using the Erd\H{o}s-Szekeres inequality for multicolour Ramsey number~\cite{erdos1935combinatorial}, we have 
$$
r_2 (3,t) \leq t (r_2 (3, t-1) - 1) + 2 < t^{t+1}
$$
for any $t \geq 2$.
For hypergraphs, it is known by Erd\H{o}s and Rado~\cite{erdos1952combinatorial} that 
$$
r_k (s,t) \leq t^{1+\binom{r_{k-1} (s-1,t)}{k-1}}
$$
 for $3 \leq k < s \leq t$.
Set $t_0 := 2^{2016}$. 
Then, 
$$
r_3 (4, t_0) \leq t_0^{1+\binom{r_2 (3,t_0)}{2}} 
< t_0^{\frac{1}{2} t_0^{2(t_0 +1)}} 
= 2^{1008 \cdot 2^{4032 (2^{2016}+1)}} 
< 2^{2^{4032(2^{2016}+1)}+10} 
< 2^{2^{2^{2028} - 4}}
= (\twr_3 (2028))^\frac{1}{16},
$$
where the tower function $\twr_i (x)$ is defined by $\twr_0 (x) = x$ and $\twr_{i+1} (x) = 2^{\twr_i (x)}$. 
By induction, we can show that $r_i (i+1, t_0) < (\twr_i (2028))^{1/16}$ for every $i \in \{ 3, \ldots, 12 \}$. 
Indeed, 
$$
\begin{aligned}
r_i (i+1, t_0) 
\leq t_0^{1+\binom{r_{i-1} (i,t_0)}{i-1}} 
< t_0^{1+\binom{(\twr_{i-1} (2028))^\frac{1}{16}}{i-1}} 
< t_0^{1+(\twr_{i-1} (2028))^\frac{i-1}{16}}
&\leq t_0^{1+(\twr_{i-1} (2028))^\frac{11}{16}} \\
< 2^{4032 ((\twr_{i-1} (2028))^\frac{11}{16}}
&< 2^{\frac{1}{16} \twr_{i-1} (2028)} = (\twr_i (2028))^\frac{1}{16}.
\end{aligned}
$$
Thus, 
$$
r_{12} (13, 2^{2016}) < (\twr_{12} (2028))^\frac{1}{16} 
= \left(\underbrace{2^{\cdot^{\cdot^{\cdot^2}}}}_{12}\hspace{-4pt}\raisebox{1.5em}{$\scriptscriptstyle 2028$}\right)^\frac{1}{16}
< \left(\underbrace{2^{\cdot^{\cdot^{\cdot^2}}}}_{16}\right)^\frac{1}{16}
< 2 \uparrow\uparrow 16.
$$

\end{proof}

\medskip
\noindent {\bf Acknowledgement.} 
This work was initiated at the workshop Homonolo 2026.
We would like to thank the organizers for providing such a wonderful environment.
The work was supported by grant no. 23-04949X of the Czech Science Foundation (GA\v{C}R) and the Charles University Grant Agency (GAUK) project number 378426.

\typeout{}
\bibliography{Graham_number}

@article{graham1971ramsey,
  title={Ramsey's theorem for $n$-parameter sets},
  author={Graham, Ronald L and Rothschild, Bruce L},
  journal={Transactions of the American Mathematical Society},
  volume={159},
  pages={257--292},
  year={1971}
}

@article{lavrov2014improved,
  title={Improved upper and lower bounds on a geometric Ramsey problem},
  author={Lavrov, Mikhail and Lee, Mitchell and Mackey, John},
  journal={European Journal of Combinatorics},
  volume={42},
  pages={135--144},
  year={2014},
  publisher={Elsevier}
}

@article{lipka2019further,
  title={Further improving of upper bound on a geometric Ramsey problem},
  author={Lipka, Eryk},
  journal={arXiv preprint arXiv:1905.05617},
  year={2019}
}

@article{erdos1952combinatorial,
  title={Combinatorial theorems on classifications of subsets of a given set},
  author={Erd{\H{o}}s, Paul and Rado, Richard},
  journal={Proceedings of the London Mathematical Society},
  volume={3},
  number={1},
  pages={417--439},
  year={1952},
  publisher={Oxford University Press}
}

@article{erdos1935combinatorial,
  title={A combinatorial problem in geometry},
  author={Erd{\H{o}}s, Paul and Szekeres, George},
  journal={Compositio mathematica},
  volume={2},
  pages={463--470},
  year={1935}
}
\bibliographystyle{plainurl}

\end{document}